\documentclass[10pt]{svproc}
\usepackage{url}

\usepackage{amsmath, amssymb}
\usepackage{graphicx}
\newcommand{\bR}{\mathbb{R}}
\newcommand{\bC}{\mathbb{C}}

\newcommand{\Mellin}{\mathcal{M}}

\begin{document}
	\mainmatter
	
	\title{Fisher Information and Prony Representability of Fractional Relaxation Models}
	\titlerunning{Fisher Information}
	\author{Dimiter Prodanov\inst{1}}
	\authorrunning{D. Prodanov}
	\tocauthor{Dimiter Prodanov}
	\institute{Laboratory of Neurotechnology, PAML-LN, Institute of Information and Communication Technologies, Sofia, Bulgaria\\
		\email{dimiter.prodanov@iict.bas.bg}}
	
	\maketitle
	
	\begin{abstract}

Relaxation spectra encode complex material and circuit dynamics. A central problem is determining when continuous spectrum models can be accurately represented by finite physical networks. This work establishes a correspondence between the Mellin transform of a relaxation spectrum and its Fisher information metric, enabling a rigorous classification of these models. We distinguish between the "finite Prony class," representable by limited exponential sums, and the "transcendental class" (e.g., log-normal, Mittag-Leffler, etc.), which requires infinite Prony approximations. Analyzing specific spectra shows that the required number of Prony elements scales differently depending on the distribution (e.g. square root of log error
for log-normal). The resulting Fisher information metric serves as a fundamental complexity measure with direct applications in viscoelastic constitutive laws and fractional-order control design.

	\end{abstract}

	\keywords{Mellin transform, Fisher information, Prony series, fractional Maxwell model, relaxation spectrum, viscoelasticity}
	
	\section{Introduction}\label{sec:intro}
	
	Relaxation phenomena are ubiquitous in nature. In the small signal/small response  perspective relaxation is linearized around the unperturbed state. Examples can be given by  stress decay in polymers, dielectric response in glasses, and electric response in resistor-capacitor networks etc. 
	The relaxation process can be described by a distribution of relaxation times -- its relaxation spectrum.
	From an empirical perspective the relaxation spectrum can be described approximately by series of decaying exponents -- a finite Prony series \cite{Prony1795}. 
  	The central question is then whether such a description is faithful, i.e. 
  	if such a spectrum admits a finite Prony representation  and when it does requires an infinite ladder of such relaxations.
	
	The present work establishes an exact correspondence between the Mellin transform of a relaxation spectrum and the Fisher information metric on the statistical manifold of log-relaxation times. We establish the so-called Mellin-fisher identity which results in a universal approximation criterion given certain uniform error.	
	Two concrete examples are presented. For the log-normal spectrum -- the maximum-entropy relaxation distribution — the required Prony modes scale as $O(\sigma\sqrt{\ln(1/\varepsilon)})$, with the Fisher information $\sigma^2$ controlling computational complexity. For the Mittag-Leffler (fractional Maxwell) spectrum, the scaling is quadratic logarithmic: $O(\ln^2(1/\varepsilon)/[\alpha(1-\alpha)])$, a direct consequence of its heavier exponential tails.

	\section{Mathematical Background}
	
	For a linear viscoelastic material, the relaxation modulus $G(t)$ and the relaxation spectrum $H(\tau) \geq 0$ are related by
	\begin{equation}
		G(t) = G_\infty + \int_0^\infty e^{-t/\tau}\,H(\tau)\,\frac{d\tau}{\tau}
	\end{equation}
	
	\subsection{Information-Geometric Background}
\begin{definition}[Fisher metric]
	For a one-parameter family of probability densities \(P(t\mid\theta)\), the Fisher metric is defined by
	\[
	I(\theta)=\int_0^\infty P(t\mid\theta)
	\left(\frac{\partial}{\partial\theta}\log P(t\mid\theta)\right)^2 dt.
	\]
\end{definition}
	
Uneyama \cite{Uneyama2025} interpreted the normalized Maxwell kernel
\(P_M(t|\tau)=\tau^{-1}e^{-t/\tau}\) as a probability density and computed its Fisher information \(I(\tau)=1/\tau^2\).
Under the reparameterization \(\xi=\ln(\tau/\tau_0)\), the Fisher metric becomes constant, \(I(\xi)=1\). This shows that the log-time coordinate is the natural affine coordinate for the relaxation-time manifold.
	
	Applying the maximum entropy principle under fixed variance in the  $\xi$ variable yields the log-normal relaxation spectrum:
	\begin{equation}
		H_{\mathrm{LN}}(\tau) = \frac{G_0}{\sqrt{2\pi \sigma^2}}\exp\!\left(-\frac{(\ln\tau-\ln\tau_0)^2}{2\sigma^2}\right),
	\end{equation}
	which is the most probable spectrum in the absence of further information.
	
	\subsection{The Mellin--Prony Framework}
	
	The Mellin-space analysis begins from the constitutive equation in  the frequency domain:
	\begin{equation}
		G^*(\omega) = G_\infty + \int_0^\infty \frac{i\omega\tau}{1+i\omega\tau}H(\tau)\frac{d\tau}{\tau}.
	\end{equation}
	Applying the Mellin transform and the convolution theorem yields the factorization \cite{Prodanov2025}:
	\begin{equation}
		\tilde{G}(s) = K(s)\tilde{H}(-s), \qquad K(s) = \pi e^{-i\pi s/2}\csc(\pi s).
	\end{equation}
	The kernel $K(s)$ has poles at all integers. It was demonstrated that a spectrum belongs to the finite Prony class $\mathcal{P}$ if and only if its pole lattice aligns with the integers and residues decouple (Theorem~1 of \cite{Prodanov2025}). 
	
	Applying this result to Uneyama's example proceeds as follows.
	The log-normal Mellin transform,
	\begin{equation}
		\tilde{H}_{\mathrm{LN}}(s) = \exp\!\left(\mu s + \tfrac{\sigma^2}{2}s^2\right), \quad \mu= \ln \tau_0
	\end{equation}
	is entire of order 2 -- hence \textbf{transcendental}, requiring an infinite Prony ladder.

	\subsection{Useful definitions}

\begin{definition}[Log-time density and two-sided Laplace transform]
	Let \(H(\tau)\) be a relaxation spectrum with finite spectral strength
	\[
	Z = \int_0^\infty H(\tau)\,\frac{d\tau}{\tau} < \infty .
	\]
	Define the logarithmic time variable \(u = \ln(\tau/\tau_0)\), where \(\tau_0\) is a characteristic relaxation time. The corresponding normalized probability density on \(\bR\) is
	\begin{equation}
	p(u) := \frac{1}{Z} H(\tau_0 e^u).
	\end{equation}
\end{definition}
			
	Assume that \(p(u)\) has an open strip of convergence for its two-sided Laplace transform, i.e., there exists an interval \(\Sigma = (\alpha, \beta) \subset \bR\) containing \(0\).
	Then for any complex \(s = \sigma + i\xi\) in the strip \(\sigma \in {\Sigma}\), the Mellin transform of \(H\) converges absolutely and defines an analytic function. Under the normalization condition, this Mellin transform coincides exactly with the two-sided Laplace transform (moment generating function) of \(p\):
	\begin{equation}
		\tilde{H}(s) = \int_0^\infty H(\tau) \tau^{s-1} d\tau = \int_{\bR} p(u) e^{su} du =: Z\tau_0^s M(s).
	\end{equation}
	Thus \(\tilde{H}(s)\) is analytic on the vertical strip \(\{ s \in \bC : \operatorname{Re}(s) \in {\Sigma} \}\).
	
	\begin{definition}[Exponentially tilted family]
		For $s \in \Sigma$, define
		\[
		p(u;s) := \frac{p(u)e^{su}}{M(s)}, \qquad
		M(s)=\int_{\mathbb{R}} p(u)e^{su}\,du.
		\]
		This is a regular one-parameter exponential family with sufficient statistic $u$.
	\end{definition}

	\section{The Central Mellin--Fisher Identity}\label{sec:corresp}
	The central theoretical result of the paper can be summarized in the following Theorem.

	\begin{theorem}[Mellin--Fisher identity]
		For the exponentially tilted family \(p(u;s)\) with \(s \in \Sigma\), the Fisher information with respect to the real parameter \(s\) is
		\begin{equation}
			g(s) := \int_{\bR} p(u;s)\left(\frac{\partial}{\partial s}\log p(u;s)\right)^2\,du.
		\end{equation}
		Thus the Fisher information satisfies
		\begin{equation}
			g(s)=\operatorname{Var}_{p(\cdot;s)}[u]
			=\frac{d^2}{ds^2}\log M(s)
			=\frac{d^2}{ds^2}\log \tilde H(s).
		\end{equation}
		In particular, at \(s=0\),
		\begin{equation}
			\left.\frac{d^2}{ds^2}\log \tilde H(s)\right|_{s=0}
			=\operatorname{Var}_p[u]
			=g(0).
		\end{equation}
	\end{theorem}
	
	\begin{proof}
		For the tilted family \(p(u;s)=p(u)e^{su}/M(s)\), the score is
		\begin{equation}
			\frac{\partial}{\partial s}\log p(u;s)
			= u-\frac{M'(s)}{M(s)}
			= u-\mathbb{E}_{p(\cdot;s)}[u].
		\end{equation}
		Hence
		\begin{equation}
			g(s)=\int p(u;s)\left(u-\mathbb{E}_{p(\cdot;s)}[u]\right)^2\,du
			=\operatorname{Var}_{p(\cdot;s)}[u].
		\end{equation}
		Differentiating \(\log M(s)\) gives
		\begin{align}
			\frac{d}{ds}\log M(s) &= \mathbb{E}_{p(\cdot;s)}[u],\\
			\frac{d^2}{ds^2}\log M(s) &= \operatorname{Var}_{p(\cdot;s)}[u]=g(s).
		\end{align}
		By Definition 1, \(\tilde H(s)=Z\,\tau_0^s M(s)\), so
		\[
		\log \tilde H(s)=\log Z+s\log\tau_0+\log M(s),
		\]
		and the second derivative of the first two terms is zero. Therefore,
		\[
		\frac{d^2}{ds^2}\log \tilde H(s)=\frac{d^2}{ds^2}\log M(s)=g(s).
		\]
	\end{proof}

	For the log-normal spectrum, $p(u)=\mathcal{N}(\mu,\sigma^2)$, so $g(0) = \sigma^2$. The curvature of the log-Mellin transform at $s=0$ directly encodes the spectral variance.
	
	\section{Prony Approximation of the Log-Normal Spectrum}
	
	\begin{theorem}[Log-normal Prony bound]\label{th:lognormal_prony}
		Let $p(u) = (2\pi\sigma^2)^{-1/2}e^{-u^2/(2\sigma^2)}$. For any $\varepsilon\in(0,1/2)$, there exists a finite Prony series with
		\begin{equation}
			N = 2M+1 \geq \frac{4\sigma}{\pi}\sqrt{2\ln(4/\varepsilon)\ln(4C_\sigma/\varepsilon)}
		\end{equation}
		geometrically spaced terms ($\tau_k = e^{k\Delta}$, $\Delta = \pi\sigma/\sqrt{\ln(4C_\sigma/\varepsilon)}$) such that $\sup_{t>0}|G(t)-G_N(t)|\leq\varepsilon$.
	\end{theorem}
	
	\begin{proof}[Proof sketch]
		\textbf{Discretization:} By Poisson summation and Paley--Wiener estimates, $|\widehat{f_t}(\xi)|\leq C_\sigma e^{-\sigma^2\xi^2/4}$, so the aliasing error $\leq\varepsilon/2$ for $\Delta\leq\pi\sigma/\sqrt{\ln(4C_\sigma/\varepsilon)}$.
		
		\textbf{Truncation:} The Gaussian tail gives $\sum_{|k|>M}f_t(k\Delta)\Delta \leq 2Q(M\Delta/\sigma)\leq\varepsilon/2$ for $M = \lceil(\sigma/\Delta)\sqrt{2\ln(4/\varepsilon)}\rceil$.
		
		\textbf{Mode count:} $N\approx \frac{2\sqrt{2}}{\pi}\sqrt{\ln(4/\varepsilon)\ln(4C_\sigma/\varepsilon)}$, confirming $N=O(\sigma\sqrt{\ln(1/\varepsilon)})$.
	\end{proof}
	
	\section{Fisher Analysis of the Mittag-Leffler Spectrum}
	
	An important class of relaxation spectra are given by the fractional Maxwell model\cite{Mainardi2010}.
	The relaxation modulus for the fractional Maxwell model with fractional order $\alpha \in (0,1)$, characteristic time $\tau_0$, and modulus scale $G_0$ is 
	\begin{equation}
		G(t) = G_0\,E_\alpha\!\bigl(-(t/\tau_0)^\alpha\bigr),
	\end{equation}
	where the one-parameter Mittag-Leffler function is defined by the power series
	\begin{equation}
		E_\alpha(z) = \sum_{k=0}^\infty \frac{z^k}{\Gamma(\alpha k + 1)},
	\end{equation}
	and is an entire function of $z$ for $\alpha > 0$. Its Laplace transform admits the simple rational form in the Laplace variable $p$:
	\begin{equation}
		\widehat{G}(p) = \int_0^\infty e^{-pt}\,G(t)\,dt = G_0\,\frac{p^{\alpha-1}}{\tau_0^{-\alpha} + p^\alpha},
		\qquad \operatorname{Re}(p) > 0.
		\label{eq:ml_laplace}
	\end{equation}
	The normalized log-time  density is:
	\begin{equation}
		p_\alpha(u) = \frac{\sin(\pi\alpha)}{2\pi[\cosh(\alpha u)+\cos(\pi\alpha)]}, \qquad u\in\bR.
		\label{eq:ml_pdf}
	\end{equation}
	The limiting cases are $p_1(u)=\delta(u)$ (single Maxwell mode) and $p_0(u)\to$ uniform (power-law, scale-free).
	
	\subsection{Mellin Transform and Fisher information}
	
	The Mellin transform of the normalized Mittag-Leffler spectrum is \cite{Mathai2010}:
	\begin{equation}
		\tilde{H}_\alpha(s) = \frac{\Gamma(s/\alpha)\,\Gamma(1-s/\alpha)}{\Gamma(s)\,\Gamma(1-s)}=\frac{\sin(\pi s)}{\sin(\pi s/\alpha)}, \qquad 0<\operatorname{Re}(s)<\alpha.
	\end{equation}
	The poles at $s\in\{-\alpha k\}\cup\{\alpha(1+k)\}$ are incommensurate with the integer poles of $\Gamma(s)\Gamma(1-s)$ for $\alpha\notin\mathbb{Q}$, and the residue decoupling condition fails for all $\alpha\in(0,1)$. Hence the Mittag-Leffler spectrum is \textbf{transcendental} for all $\alpha\in(0,1)$.
	Applying the Mellin--Fisher identity yields:
	\begin{equation}
		\frac{d^2}{ds^2}\log\tilde{H}_\alpha(s) = \frac{\pi^2}{\alpha^2\sin^2(\pi s/\alpha)} - \frac{\pi^2}{\sin^2(\pi s)}.
	\end{equation}
	Laurent expansion around $s=0$ cancels the $1/s^2$ poles, yielding:
	\begin{equation}
		g_\alpha(0) = \frac{\pi^2}{3}\!\left(\frac{1}{\alpha^2}-1\right)
	\end{equation}
	
	\subsection{Prony Approximation Bound}
	
	\begin{theorem}[Mittag-Leffler Prony bound]\label{th:ml_prony}
		For $\alpha\in(0,1)$ and $\varepsilon\in(0,1/2)$, there exists a finite Prony series with spacing $\Delta = \pi(1-\alpha)/\ln(4/\varepsilon)$ such that $\sup_{t>0}|G(t)-G_N(t)|\leq\varepsilon$, with mode count:
		\begin{equation}
			N \sim \frac{2}{\pi\alpha(1-\alpha)}\ln^2(1/\varepsilon) \quad\text{as }\varepsilon\to 0
		\end{equation}
	\end{theorem}
	
	\begin{proof}[Proof sketch]
		\textbf{Fourier decay:} The characteristic function satisfies $|\widehat{f_t}(\xi)|\leq C_\alpha e^{-\pi|\xi|(1/\alpha-1)}$, so Poisson aliasing $\leq\varepsilon/2$ requires $\Delta\leq\pi(1-\alpha)/\ln(4/\varepsilon)$.
		
		\textbf{Truncation:} Since $p_\alpha(u)\lesssim e^{-\alpha|u|}$, the tail $\leq\varepsilon/2$ for $M = \lceil\ln(4/\varepsilon)/(\alpha\Delta)\rceil$.
		
		\textbf{Mode count:} $N = 2M+1$, and substituting $\Delta$ gives $M = \frac{\ln^2(4/\varepsilon)}{\pi\alpha(1-\alpha)}$, confirming $N = O(\ln^2(1/\varepsilon))$.
	\end{proof}
	
	The contrast with the log-normal case is profound: Gaussian tails yield $\Delta\propto 1/\sqrt{\ln(1/\varepsilon)}$; exponential tails force $\Delta\propto 1/\ln(1/\varepsilon)$, and the product of this finer spacing with the same truncation range yields the log-squared penalty.

	\begin{figure}[h]
		\centering
		\includegraphics[width=0.9\textwidth]{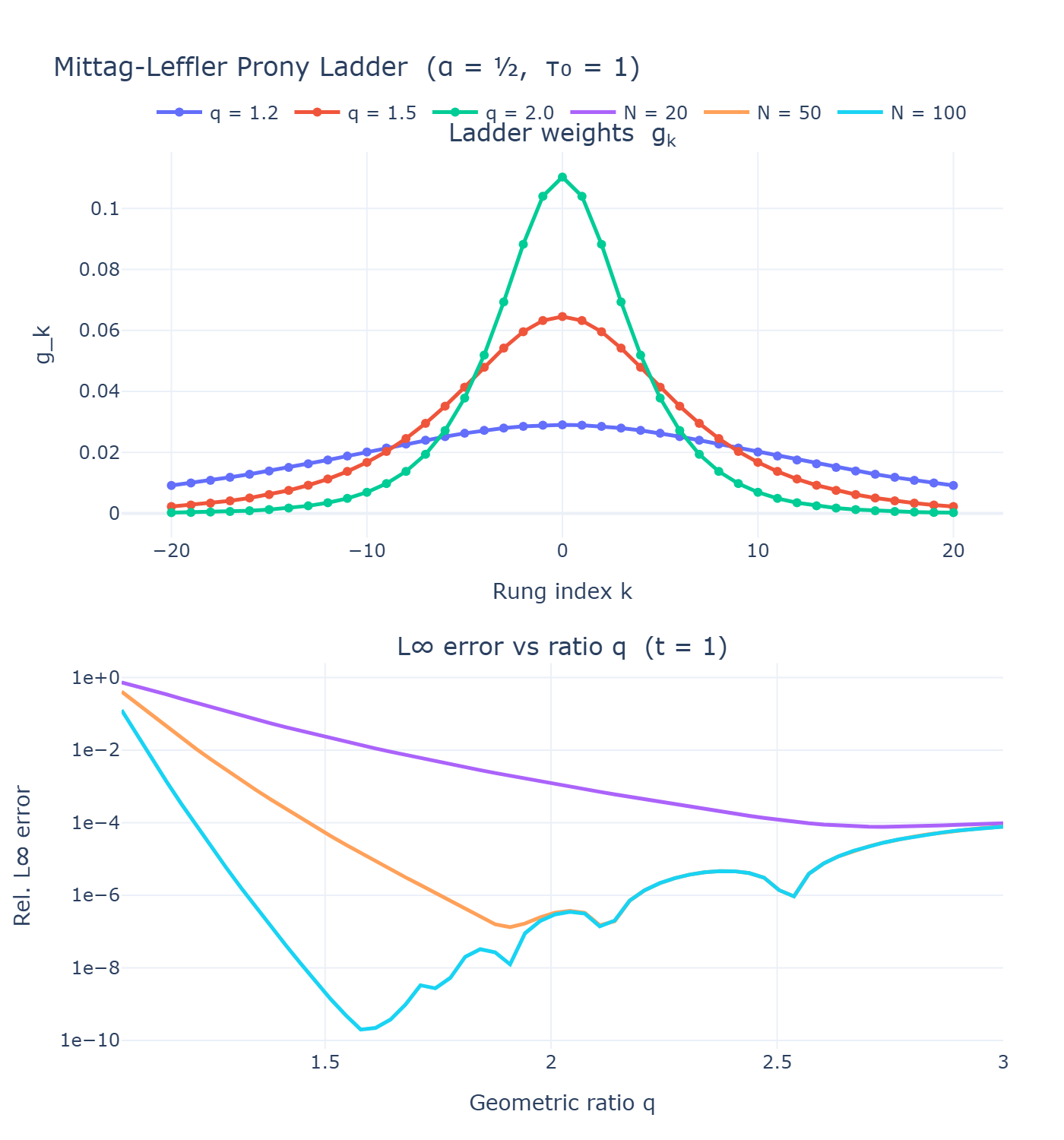}
		\caption{Mittag-Leffler Prony ladder ($\alpha=\tfrac{1}{2}$):
			\textit{Top:} ladder weights $g_k = H_c(\tau_k)\ln q$ vs.\ rung index $k$
			for $q \in \{1.2,\,1.5,\,2.0\}$.
			\textit{Bottom:} $L^\infty$ relative error vs.\ geometric ratio $q$ at $t=1$
			for $N \in \{20,\,50,\,100\}$ rungs.
			}
		\label{fig:ml_ladder}
	\end{figure}
	For the Mittag-Leffler kernel $G(t)=E_{1/2}(-\sqrt{t}) =e^t  \operatorname{erfc}( \sqrt{t})$, Figure~\ref{fig:ml_ladder}
	shows that a ladder with $N=100$ rungs and $q\approx 1.3$ achieves a
	relative $L^\infty$ error below $10^{-8}$ on $t\in[10^{-2},10^2]$.
	This covers four decades of  time with a cost equivalent to a 201-term
	Prony series -- competitive with, the rational
	Pad\'e approximants used in practice~\cite{Baumgaertel1989},
	while being derived analytically from the spectral density $H_c(\tau)$
	rather than fitted to data.
	The ladder construction used here is equivalent to trapezoidal quadrature on the log-time axis, in the spirit of Beylkin and Monz\'on \cite{Beylkin2005,Beylkin2010}. The present framework goes further by identifying Fisher information as the relevant complexity parameter and by distinguishing between spectra that admit finite Prony representations and those that are intrinsically infinite-dimensional.
		
	\section{Discussion}
	
	The Mellin–Fisher identity gives a principled way to measure the complexity of a relaxation spectrum. 
	The Fisher information of the log-time density quantifies the effective spectral width of the relaxation kernel. In this sense, Theorems~2 and~3 express approximation cost in terms of an intrinsic information-geometric scale: broader spectra require more Prony modes to reach a prescribed tolerance. For the log-normal case, the Gaussian decay in log-time leads to a square-root logarithmic growth of the mode count, whereas the Mittag--Leffler spectrum, with heavier tails, incurs a stronger logarithmic penalty. Thus the Fisher metric provides the natural bridge between spectral width and finite-dimensional approximability.

	Presented results are directly relevant for numerical modeling of viscoelastic and anomalously diffusive systems. In finite-element and boundary-element implementations, Prony ladders replace hereditary integrals with a finite set of internal variables, so the computational cost grows only linearly with the number of ladder terms rather than with the full loading history \cite{taylor1970thermomechanical}.

	\section*{Acknowledgment}
	This work was supported by the European Union's Horizon Europe programme under grant agreement No. 101086815 (VIBraTE).

	\appendix
	
	\section*{Appendix}
	
	\section{Mellin transform}
	
	For a suitable function \( f(t) \) 
	the Mellin transform is defined by the complex-valued integral
	\[
	\Mellin\{f\}(s) \equiv \tilde f(s) := \int_0^\infty t^{\,s-1} f(t)\,dt,
	\]
	whenever the integral converges absolutely in some vertical strip \( a < \Re s < b \) of the complex plane \cite{Oberhettinger1974}. 

	\section{Relation between Laplace transform and  $H(\tau)$}

	For the fractional Maxwell model, $G_\infty = 0$. Taking the Laplace transform and exchanging integrals (justified by absolute convergence for $\operatorname{Re}(p) > 0$):
	\begin{equation}
		\widehat{G}(p) = \int_0^\infty \frac{H(\tau)}{p + 1/\tau}\,\frac{d\tau}{\tau}
		= \int_0^\infty \frac{H(\tau)}{p\tau + 1}\,d\tau.
		\label{eq:laplace_spectrum}
	\end{equation}
	
	\subsection{Stieltjes inversion}
	
	Equation \eqref{eq:laplace_spectrum} is a Stieltjes transform representation. The spectrum $H(\tau)$ can be recovered by the Stieltjes--Perron inversion formula. 
	Let $p = -1/\tau + i\varepsilon$ and take the limit $\varepsilon \to 0^+$. The standard inversion identity
	\begin{equation}
		\lim_{\varepsilon \to 0^+} \frac{1}{\pi}\,\operatorname{Im}\widehat{G}\!\left(-\frac{1}{\tau} + i\varepsilon\right)
		= \frac{H(\tau)}{\tau}
		\label{eq:stieltjes_inversion}
	\end{equation}
	holds for distributions $H(\tau)$ that are locally integrable with respect to $d\tau/\tau$.
	
	Applying \eqref{eq:stieltjes_inversion} to the Laplace transform \eqref{eq:ml_laplace} with $G_0 = 1$:
	\begin{equation}
		\widehat{G}(p) = \frac{p^{\alpha-1}}{\tau_0^{-\alpha} + p^\alpha}.
	\end{equation}
	Set $p = -1/\tau + i\varepsilon = e^{\pm i\pi}/\tau$. 
	In the limit $\varepsilon \to 0^+$, the term $p^\alpha$ on the branch cut becomes
	\begin{equation}
		p^\alpha \to \tau^{-\alpha} e^{\pm i\pi\alpha} = \tau^{-\alpha}\bigl(\cos(\pi\alpha) \pm i\sin(\pi\alpha)\bigr),
	\end{equation}
	and $p^{\alpha-1} = p^\alpha / p$. 
	
	Taking the imaginary part (after rationalizing the denominator) yields
	\begin{align}
		{H(\tau)}{\tau}
		&= \frac{1}{\pi}\,\operatorname{Im}\widehat{G}\!\left(-\frac{1}{\tau} + i0^+\right) 
		= \frac{1}{\pi}\,\frac{\tau_0^{-\alpha}\tau^{1-\alpha}\sin(\pi\alpha)}
		{\tau_0^{-2\alpha} + 2\tau_0^{-\alpha}\tau^{-\alpha}\cos(\pi\alpha) + \tau^{-2\alpha}}.
	\end{align}
	
	Simplifying, the relaxation spectrum in $\tau$ is
	\begin{equation}
		H(\tau) = \frac{1}{\pi}\,\frac{(\tau/\tau_0)^\alpha \sin(\pi\alpha)}
		{1 + 2(\tau/\tau_0)^\alpha \cos(\pi\alpha) + (\tau/\tau_0)^{2\alpha}}.
		\label{eq:ml_spectrum_tau}
	\end{equation}
	
	\subsection{Transition to log-time density}
	
	Introduce the logarithmic variable $u = \ln(\tau/\tau_0)$, so that $\tau = \tau_0 e^u$ and $d\tau/\tau = du$. The spectrum transforms as a density according to
	\begin{equation}
		H(\tau)\,\frac{d\tau}{\tau} = \widehat{H}(u)\,du,
	\end{equation}
	hence the unnormalized log-time density is $\widehat{H}(u) = H(\tau_0 e^u)$. From \eqref{eq:ml_spectrum_tau}:
	\begin{equation}
		\widehat{H}(u) = \frac{1}{\pi}\,\frac{e^{\alpha u} \sin(\pi\alpha)}
		{1 + 2 e^{\alpha u}\cos(\pi\alpha) + e^{2\alpha u}}.
	\end{equation}
	
	Using the hyperbolic identity $\cosh(\alpha u) = (e^{\alpha u} + e^{-\alpha u})/2$, the denominator can be rewritten as
	\begin{equation}
		1 + 2 e^{\alpha u}\cos(\pi\alpha) + e^{2\alpha u}
		 = 2 e^{\alpha u}\bigl[\cosh(\alpha u) + \cos(\pi\alpha)\bigr]
	\end{equation}
	The factor $e^{\alpha u}$ cancels with the numerator, giving the hyperbolic-trigonometric form
	\begin{equation}
		\widehat{H}(u) = \frac{\sin(\pi\alpha)}{2\pi\bigl[\cosh(\alpha u) + \cos(\pi\alpha)\bigr]}.
	\end{equation}
	This function is already normalized and we identify the probability density $p_\alpha(u) = \widehat{H}(u)$.

	\bibliographystyle{spmpsci}
	\bibliography{mellininfog}
	
\end{document}